\documentclass[12pt]{amsart}
\usepackage[T1]{fontenc}
\usepackage{helvet}
\usepackage[utf8]{inputenc}
\usepackage{graphicx}
\usepackage{quiver}
\usepackage{tikz-cd}
\usepackage{mathtools}
\usetikzlibrary{arrows.meta,positioning,calc}
\usepackage[margin=2.5cm]{geometry}
\usepackage{amsmath,amsthm}
\usepackage{mathdots}
\usepackage{booktabs}
\usepackage{graphicx,wrapfig}
\usepackage[colorlinks=false]{hyperref}
\usepackage{ragged2e}
\usepackage{blindtext}

\usepackage[normalem]{ulem}
\usepackage{multirow,color}
\usepackage{mathabx}
\usepackage{import}
\usepackage{mathrsfs}
\usepackage{dsfont}
\usepackage{url}
\usepackage{fancyhdr}
\usepackage{verbatim}
\usepackage[inline]{enumitem}
\usepackage{color,listings}
\usepackage{amssymb,bbm}
\usepackage{diagbox}

\usepackage{caption}

\def\R{\mathbb{R}}

\def\g{\mathfrak{g}}

\def\h{\mathfrak{h}}

\def\q{\mathfrak{q}}
\def\t{\mathfrak{t}}
\def\z{\mathfrak{z}}
\def\a{\mathfrak{a}}
\newcommand{\af}{\a_f}

\theoremstyle{plain}
\newtheorem{teo}{Theorem}[section]
\newtheorem{lem}[teo]{Lemma}
\newtheorem{prop}[teo]{Proposition}
\newtheorem{cor}[teo]{Corollary}

\theoremstyle{definition}
\newtheorem{defi}[teo]{\bf Definition}
\newtheorem{exa}[teo]{\bf Example}

\theoremstyle{remark}
\newtheorem{rem}[teo]{\bf Remark}

\title[The CYT condition on $C$-spaces]{The CYT condition on $C$-spaces}

\author{Facundo Montedoro and Agustina  Ruiz Linares}

\address{Agustina Ruiz Linares\newline
 FAMAF, Universidad Nacional de C\'ordoba and CIEM, CONICET
 \newline Av. Medina Allende s/n, Ciudad Universitaria \\ 
 X5000HUA C\'ordoba\\ Argentina}
\email{agustinaruiz@unc.edu.ar}

\address{Facundo Montedoro \newline
 Department of Mathematics, Aarhus University
 \newline Ny Munkegade 118 \\ 8000 Aarhus C\\ Denmark}
\email{montedoro@math.au.dk}
\date{}

\begin{document}

\begin{abstract}
A Hermitian metric is called Calabi--Yau with torsion (CYT) if the Ricci form of its Bismut connection vanishes. On a $C$-space $M=G/K$, with $G$ compact and connected, Lauret \cite{JL} characterized when a $G$-invariant Hermitian structure $(J,g)$ is CYT. However, necessary and sufficient conditions for $(M,J)$ to admit such a metric were not known. In this paper, we solve this problem. We prove that, if $M$ is not a torus and $c_1(M,J)=0$ (a necessary condition), then $M$ admits a $G$-invariant CYT metric whenever $J_\a\a_f\neq\a_f$, and we give necessary and sufficient conditions for the case $J_\a\a_f=\a_f$. As applications, we obtain an explicit criterion for compact semisimple Lie groups in terms of Weyl chambers, and we show that the set of $G$-invariant complex structures admitting a CYT metric is open.
\end{abstract}
\maketitle

\section{Introduction}
Kähler geometry has long been the standard setting for complex differential geometry. On a Kähler manifold, the complex structure is parallel with respect to the Levi-Civita connection $\nabla^g$; this implies that its holonomy is contained in $\mathrm{U}(n)$. The metric is called Calabi--Yau (Ricci-flat) when the restricted holonomy is contained in $\mathrm{SU}(n)$.
When the metric is not Kähler and the complex structure is no longer parallel with respect to $\nabla^g$, the \textit{Bismut connection} plays an important role: it is the unique connection that preserves the metric and the complex structure and has totally skew-symmetric torsion \cite{FG1}.

A Hermitian metric on a complex manifold $(M,J)$ is called Calabi--Yau with torsion (CYT) if the restricted holonomy of its Bismut connection lies in $\mathrm{SU}(n)$ or, equivalently, if the Ricci form of this connection vanishes. This condition first appeared in physics in the work of Strominger and Hull \cite{St,H}, and it generalizes Ricci-flat Kähler metrics.

Since the Bismut Ricci form is a representative of the first Chern class, a necessary condition for $(M,J)$ to admit a CYT metric is $c_1(M,J)=0$. It was conjectured in \cite{GIP} that this condition is also sufficient on compact complex manifolds. A counterexample was found on a nilmanifold in \cite{FG0}. Deciding which complex manifolds with $c_1=0$ admit a CYT metric is a nontrivial problem. A natural place to study this condition is the class of homogeneous spaces.

In the homogeneous setting, Grantcharov \cite{G} proved that a compact complex homogeneous space with $c_1=0$ and an invariant volume form admits a homogeneous CYT metric after an appropriate
deformation of the complex structure. Moreover, CYT metrics on principal toric bundles over compact Kähler manifolds were obtained in \cite{GGP}, under certain conditions on the curvature forms of the bundle. These two settings intertwine in the class of $C$-spaces. Following Wang \cite{W}, a complex $C$-space is a compact complex manifold admitting a transitive action of a compact Lie group of biholomorphisms and with finite fundamental group.
The class includes the flag manifolds, the Calabi--Eckmann manifolds, and the even-dimensional compact Lie groups endowed with a Samelson complex structure \cite{S}.

Special Hermitian metrics on $C$-spaces have been studied by several authors. Podestà \cite{P} showed that a family of $C$-spaces containing the Calabi--Eckmann manifolds admits an invariant Chern--Einstein metric but no balanced nor SKT metrics. For CYT metrics, Lauret \cite{JL} characterized when a $G$-invariant Hermitian structure $(J,g)$ on a $C$-space $M=G/K$ is CYT (see Proposition~\ref{prop:charcyt}), and obtained necessary conditions on $J$ for the existence of a CYT metric \cite[Theorem 10.7, (i) and (ii)]{JL}, which are also sufficient when $G$ is semisimple and $\dim\a=2$ \cite[Theorem 10.7, (iii)]{JL}. The case of compact semisimple Lie groups endowed with a Samelson complex structure was studied in \cite{FG1}. By a symmetrization argument, the existence of a left-invariant CYT metric implies the existence of one which is also invariant under the right action of a maximal torus, and these metrics were characterized there. However, the existence problem, i.e.\ deciding which complex structures on a $C$-space admit a $G$-invariant CYT metric, remained open. The aim of this paper is to give necessary and sufficient conditions for a given complex structure on a $C$-space to admit a $G$-invariant CYT metric.

Let us briefly fix the notation (see Section~\ref{sec:prelim}). Let $M=G/K$ be a $C$-space with $G$ compact and connected, and let $Q$ be a bi-invariant inner product on $\g=\mathrm{Lie}(G)$ such that $Q|_{[\g,\g]}=-B_{[\g,\g]}$, where $B_{[\g,\g]}$ is the Killing form on $[\g,\g]$. The Tits fibration $H/K\to G/K\to G/H$ has a torus as fiber and a flag manifold $F=G/H$ as base. The tangent space of $M$, at any point, splits as $T_oM\equiv \mathfrak p=\a\oplus \q$, where $\a$ is the tangent space of the torus fiber and $\q$ is the tangent space of the flag manifold $F$.
Every $G$-invariant complex structure is of the form $J=(J_\a,J_\q)$ (see \cite[Theorem 1.3]{NW}), where $J_\a$ is an arbitrary complex structure on $\a$, and $J_\q$ is determined by a choice of positive roots. The complex structure $J_\q$ defines the Koszul vector $Z_{J_\q}\in\z(\h)=\z(\mathfrak k)\oplus \a_f$, where $\a_f=\a\cap [\g,\g]$ and $\mathfrak k =\mathrm{Lie}(K)$. Grantcharov \cite{G} proved a characterization of $c_1=0$ in terms of the Koszul vector: $c_1=0$ if and only if $Z_{J_\q}\in\a_f$. Moreover, the set formed by all the metric Koszul vectors $Z_{J_\q,g_\q}$ associated to a $G$-invariant metric $g_\q$ on $\q$ forms an open cone
\begin{equation*}
    C(J_\q)=\left \{Z_{J_\q,g_\q}: g_\q   \right\} \subset \z(\mathfrak k)\oplus\a_f.
\end{equation*}
For $Z\in \g$, we denote by $Z_\a$ its $Q$-orthogonal projection onto $\a$. With the notation set, we are ready to state our main result.

\begin{teo}\label{teo:intro}
    Let $(M=G/K, J=(J_\a,J_\q))$ be a complex $C$-space which is not a torus and such that $c_1(M,J)=0$ (i.e.\ $Z_{J_\q}\in\af$). Then $(M,J)$ admits a $G$-invariant CYT metric if and only if one of the following holds:
    \begin{itemize}
        \item[\emph{(a)}] $J_\a \af \neq \af$;
        \item[\emph{(b)}] $J_\a \af =\af$ and there exists $Z\in C(J_\q)$ such that $ Q(Z_{J_\q},J_\a Z_\a)=0$.
    \end{itemize}
\end{teo}

Therefore, in case \emph{(a)} the necessary condition $c_1=0$ is also sufficient. This always happens when $\dim \a_f$ is odd.

A relevant consequence of this characterization is that the set of $G$-invariant complex structures admitting a $G$-invariant CYT metric is open (Corollary~\ref{cor:open}). This is in contrast with the case of nilmanifolds (see \cite{FG0}). It also extends \cite[Remark 10.10]{JL}, where openness is obtained for $G$ semisimple and $\dim\a=2$.

Let $C^G$ be the set of $G$-invariant complex structures on $M$. Every $J\in C^G$ is of the form $J=(J_\a,J_\q)$, where $J_\q$ takes finitely many values $J_\q^1,\ldots,J_\q^k$ and $J_\a$ is an arbitrary complex structure on $\a$.
Hence $C^G=C_1\sqcup \cdots\sqcup C_k$, where $C_i=\{J=(J_\a,J_\q^i) \}$, and each $C_i$ is open and closed in $C^G$.
Among the conditions studied in \cite{JL}, the conditions $c_1=0$, balanced and LCK depend only on $J_\q$, so they hold either on the whole $C_i$ or on none of it \cite[\S12]{JL}. In contrast, by Theorem~\ref{teo:intro} the existence of a CYT metric depends on $J_\a$.

Condition \emph{(b)} can be checked in finitely many steps. Indeed, Proposition~\ref{prop:sign} shows that, when $J_\a \a_f=\a_f$, a $G$-invariant CYT metric exists if and only if the numbers
\[
c_\alpha(J_\a)=Q\big(Z_{J_\q},J_\a(Z_\alpha)_\a\big),\qquad \alpha\in\Pi_\q,
\]
take both strictly positive and strictly negative values, where $\Pi_\q$ is the set of simple complementary roots and $Z_\alpha=(iH_\alpha)_{\z(\h)}$ is the $Q$-orthogonal projection of the simple coroot onto $\z(\h)$. For compact semisimple Lie groups, the criterion can be made explicit in terms of Weyl chambers (Corollary~\ref{cor:ss}): $(G,J)$ admits a $G$-invariant CYT metric if and only if $J_\a^{\top}Z_{J_\q}$ does not lie in the closure of the Weyl chamber of $\Delta^+$ or of its negative.
In particular, existence is decided by the position of a single vector with respect to the Weyl chambers, instead of in terms of an equation on the metric as in \cite[Theorem 4.2]{FG1}. For $\mathrm{SU}(n)$ it reduces to a condition on the signs of the column sums of the matrix of $J_\a$ in the basis of simple coroots.

The paper is organized as follows. In Section~\ref{sec:prelim} we fix notation and recall the facts on $C$-spaces and on the CYT condition that we need. Section~\ref{sec:main} contains the proof of Theorem~\ref{teo:intro}, the sign criterion, the case of semisimple Lie groups, and the openness of the set of complex structures. Finally, an example on $\mathrm{SU}(n)$.

\textbf{AI disclosure.} The development of this work was an iterative process. It started with a counterexample in a basic case (compact semisimple Lie groups with $\dim\a=4$), which was obtained by prompting an AI assistant (Claude and ChatGPT) to produce it, following a direction proposed by the second author. The second author then studied the structure of this example, generalized it to the statement of condition (b) in Theorem~\ref{teo:main}, and proved it in the case $J_\a\a_f=\a_f$. The first author also used an AI assistant (Claude) throughout his part of the work: several arguments, in particular for the case $J_\a\af\neq\af$, Proposition~\ref{prop:sign} and Corollaries~\ref{cor:ss} and~\ref{cor:open}, were developed in iterative discussions with it.
All mathematical statements and proofs were reviewed by both authors, who take full responsibility for the content of this paper.

\section{Preliminaries}\label{sec:prelim}
\subsection{Complex C-spaces}
In this section we gather some facts and results from \cite{JL} concerning complex C-spaces that will be used throughout this work. The notation follows the same reference.

Let $M=G/K$ be an almost-effective homogeneous space, where $G$ is a compact and connected Lie group and $K\subset G$ is a connected closed subgroup. We denote by $\g$ and $\mathfrak k$ the corresponding Lie algebras. We say that $M$ is a \textit{$C$-space} if there exists a Lie subalgebra $\h\subset\g$ such that
$$
\h=C_{\g}(\z(\h)),
\qquad
\mathfrak k\subset\h,
\qquad
[\mathfrak h,\mathfrak h]=[\mathfrak k,\mathfrak k],
$$
where $\z(\h)$ denotes the center of $\h$ and $C_{\g}(\z(\h))$ its centralizer in $\g$.

Let $H$ be the connected closed subgroup of $G$ with Lie algebra $\h$. The subalgebra $\h$ determines a fibration
\begin{equation*}
H/K \longrightarrow M=G/K \longrightarrow F=G/H,
\end{equation*}
where $F$ is a flag manifold and $H/K$ is a torus. This is the Tits fibration of $M$.

Write $\g_f=[\g,\g]$ and $\h_f=\h\cap\g_f$; then
$
F=G_f/H_f,
$
where $G_f=[G,G]$ and $H_f=H\cap G_f$. Up to a finite cover and replacing the transitive group by a smaller one, we can assume that $G=G_f\times T$ for some torus $T$ and $K\subset H_f$ \cite[Remark 1.2 and Proposition 3.4]{JL}; from now on, $G$-invariant refers to the action of this (possibly smaller) group. Fix a bi-invariant inner product $Q$ on $\g$ such that
$$
Q|_{\g_f}=-B_{\g_f}.
$$
with $B_{\g_f}$ the Killing form of $\g_f=[\g,\g]$.

The $Q$-orthogonal reductive decomposition of the flag manifold is 
$ \g_f=\h_f\oplus\q$. Moreover, if $\af$ denotes the $Q$-orthogonal complement of $\z(\mathfrak k)$ in $\z(\h_f)$, then
$$
\z(\h_f)=\z(\mathfrak k)\oplus\af.
$$

Consequently, setting $\a=\af\oplus\z(\g)$,
the reductive decomposition of $M=G/K$ can be written as
\begin{equation*}
\g=\mathfrak k\oplus\mathfrak p,
\qquad
\mathfrak p=\a\oplus\q,
\end{equation*}
or, more explicitly,
\begin{equation*}
\g=
[\mathfrak h_f,\mathfrak h_f]
\oplus
\z(\mathfrak k)
\oplus
\af
\oplus
\z(\g)
\oplus
\q,
\end{equation*}
where

$$
\mathfrak k=[\mathfrak h_f,\mathfrak h_f]\oplus\z(\mathfrak k).
$$

Finally, let $\Delta$ be the root system of $\g_f^{\mathbb C}$ with respect to a maximal torus $\mathfrak t\subset\mathfrak h_f$. If $\Delta_\q$ denotes the set of complementary roots of the flag manifold $F=G_f/H_f$, then the complexification of the tangent space of the flag is

$$
\q^{\mathbb C}
=
\bigoplus_{\alpha\in\Delta_\q}\mathfrak g_\alpha.
$$

With respect to this decomposition, we consider the $G$-invariant complex structures $J=(J_\a,J_\q)$, where $J_\a$ is a complex structure on $\a$ and $J_\q$ is determined by the choice of a positive system $\Delta^+$ of $\Delta$ compatible with $\h_f$ (that is, such that the simple roots of $\Delta_\h^+:=\Delta^+\cap\Delta_\h$ are simple roots of $\Delta^+$, where $\Delta_\h$ is the root system of $\h_f^{\mathbb C}$), through $\Delta_\q^+:=\Delta^+\cap\Delta_\q$, that is, $J_\q|_{\g_\alpha}=\pm i$ for $\alpha\in\pm\Delta_\q^+$. By \cite[Theorem 3.12 and Proposition 3.13]{JL}, every $G$-invariant complex structure on $M$ is of this form up to a $G$-equivariant diffeomorphism of $M$, which preserves the existence of $G$-invariant CYT metrics. In the same fashion, we consider $G$-invariant metrics $g=g_\a+g_\q$,
where $(J_\a,g_\a)$ is Hermitian and
\[
g_\q
=
\sum_{\alpha\in\Delta_\q^+}
x_\alpha(-B_\g)|_{\q_\alpha},
\qquad
x_\alpha>0,
\qquad
x_\alpha=x_\beta\ \text{ if }\ \alpha|_{\z(\h_f)}=\beta|_{\z(\h_f)},
\]
where $\q_\alpha:=(\g_\alpha\oplus\g_{-\alpha})\cap\g_f$ (see \cite[(3.21)]{JL}).

For $\alpha\in\Delta$, $H_\alpha\in\mathfrak t^{\mathbb C}$ denotes the vector dual to $\alpha$ as in \cite{JL}, so that $iH_\alpha\in\t$; for a vector $X$ we write $X_{\z(\h_f)}$ and $X_\a$ for its $Q$-orthogonal projections onto $\z(\h_f)$ and $\a$, respectively.

The choice of $J_\q$ gives rise to the \textit{Koszul vector}
\[
Z_{J_\q}
=
\sum_{\alpha\in\Delta_\q^+}(iH_\alpha)_{\z(\h_f)}
\in
\z(\h_f)
=
\z(\mathfrak k)\oplus\af.
\]
Recall that $c_1(M,J)=0$ if and only if $Z_{J_\q}\in\af$ \cite[Theorem 2]{G}.
Likewise, to a metric $g_\q$ as above we associate its \textit{metric Koszul vector}
\[
Z_{J_\q,g_\q}
=
\sum_{\alpha\in\Delta_\q^+}
x_\alpha^{-1}(iH_\alpha)_{\z(\h_f)}.
\]
As the coefficients $x_\alpha$ range over the positive real numbers, these vectors form the open cone
\begin{equation}\label{eq:cone}
C(J_\q)
=
\left\langle
Z_\alpha:\alpha\in\Delta_\q^+
\right\rangle_{\mathbb R_{>0}}
=
\left\langle
Z_\alpha:\alpha\in\Pi_\q
\right\rangle_{\mathbb R_{>0}},
\qquad
Z_\alpha:=(iH_\alpha)_{\z(\h_f)},
\end{equation}
where $\Pi_\q$ denotes the set of simple complementary roots (the simple roots of $\Delta^+$ that do not lie in $\Delta_\h$, where $\Delta_\h$ is the root system of $\h_f^{\mathbb C}$). The second description follows since every positive root is a non-negative integer combination of simple roots. In particular, we have 
$Z_{J_\q}\in C(J_\q)$ and, if $Z_{J_\q}\in\af$, then $Q(Z_{J_\q},Z_\a)>0$ for all $Z\in C(J_\q)$.

\subsection{Calabi-Yau with Torsion}
Let $(M^{2n},J,g)$ be a Hermitian manifold. The \textit{Bismut connection} $\nabla^b$ is defined as
\begin{equation}\label{eq:nabla_b}
    g(\nabla^b_X Y,Z)=g(\nabla^g_X Y,Z)-\frac{1}{2}d^c\omega(X,Y,Z), \quad \forall X,Y,Z\in\mathfrak{X}(M),
\end{equation}
where $\nabla^g$ is the Levi-Civita connection of $(M,g)$, $\omega:=g(J\cdot,\cdot)$ is the fundamental $2$-form and $d^c\omega:=d\omega(J\cdot,J\cdot,J\cdot)$.

Given a $g$-orthonormal frame $\{e_j\}_{j=1}^{2n}$,   the first \textit{Ricci form} associated to the connection $\nabla^b$ is given by
\begin{equation*}
    \rho^b(X,Y):=-\frac{1}{2} \sum_{j=1}^{2n} g\left( R^b(X,Y)e_j,Je_j \right),
\end{equation*}
where   $R^{b}$ is the curvature tensor of $\nabla^b$.

\begin{defi}
    A Hermitian structure $(J,g)$ is called \textit{Calabi-Yau with torsion} (CYT) if the Bismut Ricci form  vanishes identically, i.e. $\rho^b\equiv 0$.
\end{defi}

The following proposition gives a characterization of  CYT metrics in the context of C-spaces. 

\begin{prop}\cite[Proposition 10.2]{JL}\label{prop:charcyt}
    A Hermitian C-space $(M=G/K,J,g)$ is CYT if and only if $Z_{J_\q}\in \af$ and \begin{equation}\label{eq:charcyt}
        g_\a\left( \left( Z_{J_\q,g_\q}\right)_\a, A \right)=Q(Z_{J_\q},A)\quad \forall A\in\af.
    \end{equation}
\end{prop}

When $Z_{J_\q}\in\af$, we consider the linear functional
\[
\lambda:\a\to\R,\qquad \lambda(A):=Q(Z_{J_\q},A).
\]
In the next section we give a complete characterization of the $C$-spaces admitting a $G$-invariant CYT metric.

\section{Main Theorem}\label{sec:main}

From now on, consider $M= G/K$ a C-space with $J=(J_\a,J_\q)$ a complex structure as before. 

\begin{rem}\label{rem:torus}
If $\Delta_\q=\emptyset$, then $M$ is a torus, so every $G$-invariant Hermitian metric on $M$ is flat and K\"ahler, and hence CYT.
\end{rem}

The following elementary lemma will be used to construct the metric $g_\a$.

\begin{lem}\label{lem:herm}
Let $J$ be a complex structure on a real vector space $V$, $w\in V$ and $\nu\in V^*$ such that $\nu(w)>0$ and $\nu(Jw)=0$. Then there exists a $J$-Hermitian inner product $g$ on $V$ such that $g(w,\cdot)=\nu$.
\end{lem}

\begin{proof}
Consider the $J$-invariant subspaces $\mathfrak v:=\mathrm{span}_\R\{w,Jw\}$ and $\mathfrak m:=\ker\nu\cap J(\ker\nu)$. They have trivial intersection: if $sw+tJw\in\mathfrak m$, then
$$0=\nu(sw+tJw)=s\,\nu(w),\qquad 0=\nu\big(J(sw+tJw)\big)=-t\,\nu(w),$$
so $s=t=0$. Since $\dim\ker\nu=\dim V-1$ is odd, $\ker\nu$ is not $J$-invariant and $\dim\mathfrak m=\dim V-2$, hence $V=\mathfrak v\oplus\mathfrak m$. Let $g_{\mathfrak m}$ be any $J$-Hermitian inner product on $\mathfrak m$ (for instance, the restriction of $h+h(J\cdot,J\cdot)$ for any inner product $h$), and define $g$ by $\mathfrak v\perp_g\mathfrak m$, $g|_{\mathfrak m}=g_{\mathfrak m}$ and
$$g(w,w)=g(Jw,Jw)=\nu(w),\qquad g(w,Jw)=0.$$
Then $g$ is a $J$-Hermitian inner product, and for $A=sw+tJw+m$, $m\in\mathfrak m$, we have $g(w,A)=s\,\nu(w)=\nu(A)$, since $\nu(Jw)=0=\nu(m)$.
\end{proof}

\begin{teo}\label{teo:main}
    Let $(M=G/K, J=(J_\a,J_\q))$ be a complex C-space which is not a torus and such that $c_1(M,J)=0$ (i.e.\ $Z_{J_\q}\in\af$). Then $(M,J)$ admits a $G$-invariant CYT metric if and only if one of the following holds:
    \begin{itemize}
        \item[\emph{(a)}] $J_\a \af \neq \af$
        \item[\emph{(b)}] $J_\a \af =\af$ and there exists $Z\in C(J_\q)$ such that
    \begin{equation}\label{eq:cond}
         Q(Z_{J_\q},J_\a Z_\a)=0
    \end{equation}
    where $Z_\a$ denotes the $Q$-orthogonal projection of $Z$ onto $\a$.
    \end{itemize}
\end{teo}

\begin{proof}

    Suppose that $(M,J)$ admits a $G$-invariant CYT metric, which by \cite[Remark 5.2]{JL} can be assumed to be of the form $g=g_\a+g_\q$. If $J_\a \af \neq \af$ then (a) holds. On the other hand, assume $J_\a \af =\af $ and set $Z:=Z_{J_\q,g_\q}\in C(J_\q)$. By Proposition~\ref{prop:charcyt}, $g_\a$ satisfies \eqref{eq:charcyt}, that is, $g_\a(Z_\a,A)=Q(Z_{J_\q}, A)$ for all $A\in\af$. Taking $A=J_\a Z_\a$, which lies in $\af$ since $Z_\a\in\af$ and $J_\a\af=\af$,
    \begin{equation*}
        Q(Z_{J_\q},J_\a Z_\a)=g_\a(Z_\a,J_\a Z_\a)=0,
    \end{equation*}
    because $g_\a$ is $J_\a$-Hermitian. Hence $Z$ satisfies \eqref{eq:cond} and (b) holds.

Conversely, by Proposition~\ref{prop:charcyt} it suffices to find $g_\q$ and an inner product $g_\a$ compatible with $J_\a$ on $\a$ such that \eqref{eq:charcyt} holds. Since $C(J_\q)\subset\z(\mathfrak k)\oplus\af$ and $\z(\mathfrak k)\perp_Q\af$, for any $g_\q$ the vector $(Z_{J_\q,g_\q})_\a$ is the $Q$-orthogonal projection of $Z_{J_\q,g_\q}$ onto $\af$, and
\begin{equation}\label{eq:lampos}
\lambda((Z_{J_\q,g_\q})_\a)=Q(Z_{J_\q},Z_{J_\q,g_\q})>0
\end{equation}
by Section~1.1, as $M$ is not a torus.

Assume (b) and let $g_\q$ be the metric on $\q$ such that $Z_{J_\q,g_\q}=Z$ with $Z$ as in \eqref{eq:cond}. Then $\lambda(Z_\a)>0$ and $\lambda(J_\a Z_\a)=0$, so Lemma~\ref{lem:herm} with $\nu=\lambda$ gives a $J_\a$-Hermitian inner product $g_\a$ with $g_\a((Z_{J_\q,g_\q})_\a,\cdot)=\lambda$ on $\a$, which implies \eqref{eq:charcyt}.

Assume (a), and let $\mathfrak b:=\af\cap J_\a\af$, a proper subspace of $\af$ (otherwise $\af\subset J_\a\af$ and both coincide by dimension). For $X\in\af$ we have
\begin{equation}\label{eq:b}
J_\a X\in\af\iff X\in J_\a^{-1}\af=J_\a\af\iff X\in\mathfrak b.
\end{equation}
The set $\{(Z_{J_\q,g_\q})_\a: g_\q\}$ is the image of the open cone $C(J_\q)\subset\z(\mathfrak k)\oplus\af$ under the projection onto $\af$, hence a nonempty open subset of $\af$, and so it is not contained in $\mathfrak b$. Choose $g_\q$ such that $(Z_{J_\q,g_\q})_\a\notin\mathfrak b$; by \eqref{eq:b}, $J_\a ((Z_{J_\q,g_\q})_\a)\notin\af$. Therefore $\lambda|_{\af}$ extends to $\nu\in\a^*$ with $\nu(J_\a(Z_{J_\q,g_\q})_\a )=0$ (define $\nu=\lambda$ on $\af$ and $\nu(J_\a (Z_{J_\q,g_\q})_\a)=0$ on $\af\oplus\R J_\a (Z_{J_\q,g_\q})_\a$, and extend arbitrarily). Since $(Z_{J_\q,g_\q})_\a\in\af$, $\nu((Z_{J_\q,g_\q})_\a)=\lambda((Z_{J_\q,g_\q})_\a)>0$ by \eqref{eq:lampos}, and Lemma~\ref{lem:herm} gives a $J_\a$-Hermitian inner product $g_\a$ with $g_\a((Z_{J_\q,g_\q})_\a,\cdot)=\nu$, which in particular satisfies \eqref{eq:charcyt}.

\end{proof}

\begin{rem}\label{rem:odd}
Since $J_\a$-invariant subspaces are even-dimensional, condition (a) in Theorem~\ref{teo:main} always holds when $\dim\af$ is odd. Therefore, if $\dim\af$ is odd, then $(M,J)$ admits a $G$-invariant CYT metric if and only if $c_1(M,J)=0$.
\end{rem}

The following sign criterion makes condition (b) of Theorem~\ref{teo:main} completely explicit. For a complex structure $J_\a$ on $\a$ and $\alpha\in\Pi_\q$ put
\begin{equation}\label{eq:calpha}
    c_\alpha(J_\a):=Q\big(Z_{J_\q},J_\a (Z_\alpha)_\a\big),
\end{equation}
where $(Z_\alpha)_\a=\pi_{\af}(Z_\alpha)$ is the $Q$-orthogonal projection of $Z_\alpha$ onto $\a$. Note that $c_\alpha(J_\a)$ depends continuously (in fact linearly) on $J_\a$.

\begin{prop}\label{prop:sign}
Let $(M=G/K,J=(J_\a,J_\q))$ be a complex $C$-space which is not a torus, with $Z_{J_\q}\in\af$ and $J_\a\af=\af$. Then the numbers $c_\alpha(J_\a)$, $\alpha\in\Pi_\q$, are not all zero, and $(M,J)$ admits a $G$-invariant CYT metric if and only if there exist $\beta,\gamma\in\Pi_\q$ such that
\[
c_\beta(J_\a)>0>c_\gamma(J_\a).
\]
\end{prop}

\begin{proof}
Let $Z=\sum_{\alpha\in\Pi_\q}s_\alpha Z_\alpha\in C(J_\q)$ with $s_\alpha>0$. Then $Z_\a=\sum_\alpha s_\alpha(Z_\alpha)_\a$ and
\begin{equation}\label{eq:star}
    Q(Z_{J_\q},J_\a Z_\a)=\sum_{\alpha\in\Pi_\q}s_\alpha\,c_\alpha(J_\a).
\end{equation}
Since $C(J_\q)$ is open in $\z(\mathfrak k)\oplus\af$, the vectors $Z_\alpha$, $\alpha\in\Pi_\q$, span $\z(\mathfrak k)\oplus\af$, so the vectors $(Z_\alpha)_\a=\pi_{\af}(Z_\alpha)$ span $\af$. If all the $c_\alpha(J_\a)$ vanished, then $Z_{J_\q}$ would be $Q$-orthogonal to $J_\a\af=\af$; as $Z_{J_\q}\in\af$ this forces $Z_{J_\q}=0$, which is not the case since $M$ is not a torus. Hence the $c_\alpha(J_\a)$ are not all zero.

Since $J_\a\af=\af$, Theorem~\ref{teo:main} says that $(M,J)$ admits a CYT metric if and only if (b) holds, i.e. by \eqref{eq:star}, if and only if there are $s_\alpha>0$ with $\sum_\alpha s_\alpha c_\alpha(J_\a)=0$. If such $s_\alpha$ exist, then, as the $c_\alpha(J_\a)$ are not all zero, they take both signs.

Conversely, assume that $c_\beta(J_\a)>0>c_\gamma(J_\a)$ for some $\beta,\gamma\in\Pi_\q$, and let $S_+>0$ (resp.\ $S_->0$) be the sum of the positive numbers $c_\alpha(J_\a)$ (resp.\ of the absolute values of the negative ones), $\alpha\in\Pi_\q$. Put $s_\alpha:=1/S_+$ if $c_\alpha(J_\a)>0$, $s_\alpha:=1/S_-$ if $c_\alpha(J_\a)<0$, and $s_\alpha:=1$ otherwise. Then $\sum_\alpha s_\alpha c_\alpha(J_\a)=1-1=0$, so $Z:=\sum_{\alpha\in\Pi_\q}s_\alpha Z_\alpha\in C(J_\q)$ satisfies \eqref{eq:cond} by \eqref{eq:star}, and (b) holds.
\end{proof}

\begin{cor}\label{cor:ss}
Let $G$ be a compact semisimple Lie group, $M=G$, and let $J=(J_\a,J_\q)$ be a $G$-invariant complex structure with $J_\q$ given by a positive system $\Delta^+$. Let $J_\a^{\top}$ denote the transpose of $J_\a$ with respect to $Q=-B_\g$ and let $\overline{\mathrm{Ch}(\pm\Delta^+)}$ be the union of the closed Weyl chamber $\overline{\mathrm{Ch}(\Delta^+)}=\{Y\in\t:\ \alpha(-iY)\ge0\ \forall\alpha\in\Delta^+\}$ and its negative. Then $(G,J)$ admits a $G$-invariant CYT metric if and only if
\[
J_\a^{\top}Z_{J_\q}\ \notin\ \overline{\mathrm{Ch}(\pm\Delta^+)}.
\]
\end{cor}

\begin{proof}
Since $G$ is semisimple and $M=G$, $M$ is not a torus, $\a=\af=\t$, $\Pi_\q=\Pi$ is the set of simple roots of $\Delta^+$ and $Z_\alpha=iH_\alpha$; in particular $Z_{J_\q}\in\af$ and $J_\a\af=\af$. As $Q(Y,iH_\alpha)=\alpha(-iY)$ for all $Y\in\t$, the numbers defined in \eqref{eq:calpha} are
\[
c_\alpha(J_\a)=Q(Z_{J_\q},J_\a(iH_\alpha))=Q(J_\a^{\top}Z_{J_\q},iH_\alpha)=\alpha(-iJ_\a^{\top}Z_{J_\q}),\qquad\alpha\in\Pi.
\]
Since $\overline{\mathrm{Ch}(\Delta^+)}=\{Y\in\t:\ \alpha(-iY)\ge0\ \forall\alpha\in\Pi\}$, these numbers take both signs if and only if $J_\a^{\top}Z_{J_\q}\notin\overline{\mathrm{Ch}(\pm\Delta^+)}$, and the corollary follows from Proposition~\ref{prop:sign}.
\end{proof}

We now turn to the set of complex structures admitting CYT metrics. Let $C^G$ be the set of $G$-invariant complex structures on $M$ as a subset of $\mathrm{End}(\mathfrak p)$. Each $J\in C^G$ is of the form $J=(J_\a,J_\q)$ with $J_\q$ one of finitely many structures determined by $\Delta^+$ and $J_\a$ an arbitrary complex structure on $\a$; hence $C^G$ is a finite disjoint union of copies of $\mathcal J(\a):=\{J_\a\in\mathrm{End}(\a):J_\a^2=-I\}$, each of them open and closed in $C^G$. Let $C^G_{\mathrm{CYT}}\subset C^G$ be the subset of those $J$ admitting a $G$-invariant CYT metric. By Proposition~\ref{prop:charcyt}, $C^G_{\mathrm{CYT}}$ is contained in the union of those components with $Z_{J_\q}\in\af$.

\begin{cor}\label{cor:open}
The set $C^G_{\mathrm{CYT}}$ is open in $C^G$.
\end{cor}

\begin{proof}
If $M$ is a torus, then $C^G_{\mathrm{CYT}}=C^G$ by Remark~\ref{rem:torus}, so we can assume that $M$ is not a torus. By the remark above it suffices to fix $J_\q$ with $Z_{J_\q}\in\af$ and prove that $\mathcal C:=\{J_\a\in\mathcal J(\a):(J_\a,J_\q)\in C^G_{\mathrm{CYT}}\}$ is open in $\mathcal J(\a)$. The set $\{J_\a: J_\a\af\neq\af\}$ is open, because $\{J_\a:J_\a\af=\af\}=\{J_\a:J_\a\af\subset\af\}$ is closed, and it is contained in $\mathcal C$ by Theorem~\ref{teo:main}(a).

Let $J_\a\in\mathcal C$ with $J_\a\af=\af$. By Proposition~\ref{prop:sign} there are $\beta,\gamma\in\Pi_\q$ with $c_\beta(J_\a)>0>c_\gamma(J_\a)$. Since $J_\a'\mapsto c_\alpha(J_\a')$ is continuous, there is a neighborhood $\mathcal U$ of $J_\a$ in $\mathcal J(\a)$ such that $c_\beta(J_\a')>0>c_\gamma(J_\a')$ for all $J_\a'\in\mathcal U$. If $J_\a'\in\mathcal U$ satisfies $J_\a'\af\neq\af$, then $J_\a'\in\mathcal C$ by Theorem~\ref{teo:main}(a); if $J_\a'\af=\af$, then $J_\a'\in\mathcal C$ by Proposition~\ref{prop:sign}. Thus $\mathcal U\subset\mathcal C$, and $\mathcal C$ is open.
\end{proof}

This extends \cite[Remark 10.10]{JL}, where openness is obtained for $G$ semisimple and ${\dim\a=2}$.

\begin{rem}\label{rem:orth}
If $Z_{J_\q}\in\af$ and $J_\a$ is $Q$-orthogonal, i.e.\ $Q(J_\a\cdot,J_\a\cdot)=Q(\cdot,\cdot)$, then $(M,J)$ admits a CYT metric: indeed, the normal metric $g=Q|_{\mathfrak p}$ is compatible with $J$, and since $x_\alpha=1$ for all $\alpha$, we have $(Z_{J_\q,g_\q})_\a=Z_{J_\q}$ and $g_\a=Q|_\a$, so \eqref{eq:charcyt} holds trivially (cf.\ \cite[\S10]{JL}).
\end{rem}

\begin{exa}
Let $M=G=\mathrm{SU}(n)$, with $n$ odd so that $\dim G$ is even. Then $\Delta_\q=\Delta$ and $\a=\af$ is a maximal torus. We identify $\a=\{x\in\R^n:\sum x_i=0\}$, so that $Q(x,y)=\kappa\sum_jx_jy_j$ for some $\kappa>0$. Take the standard positive roots, with simple roots $\alpha_k=e_k-e_{k+1}$, $k=1,\dots,n-1$, and let $Z_k=e_k-e_{k+1}$ be the simple coroots. Then $\{Z_1,\dots,Z_{n-1}\}$ is a basis of $\a$ and
$$Z_{J_\q}=\sum_{\beta\in\Delta^+}Z_\beta=(n-1,\,n-3,\,\dots,\,1-n).$$
Let $J_\a$ be a complex structure on $\a$ and let $(m_{lk})$ be its matrix in the basis $\{Z_k\}$, i.e.\ $J_\a Z_k=\sum_l m_{lk}Z_l$. Here $\Pi_\q=\{\alpha_1,\dots,\alpha_{n-1}\}$ and $J_\a\af=\af$. Since $Q(Z_{J_\q},Z_l)=\kappa\big((n+1-2l)-(n-1-2l)\big)=2\kappa$ for every $l$, we get
$$c_{\alpha_k}(J_\a)=Q(Z_{J_\q},J_\a Z_k)=\sum_{l}m_{lk}\,Q(Z_{J_\q},Z_l)=2\kappa\,\sigma_k,\qquad \sigma_k:=\sum_{l=1}^{n-1}m_{lk}.$$
Hence, by Proposition~\ref{prop:sign}, $(\mathrm{SU}(n),J)$ admits a $G$-invariant CYT metric if and only if $\sigma_k>0$ for some $k$ and $\sigma_{k'}<0$ for some $k'$, i.e.\ if and only if the column sums of $(m_{lk})$ take both a positive and a negative value.

    Consider $n=5$, with $\kappa=10$, i.e.
    $$Q(x,y)=10\sum_jx_jy_j,\qquad x,y\in \a.$$
    The simple coroots are
$$Z_1=(1,-1,0,0,0),\ \ Z_2=(0,1,-1,0,0),\ \ Z_3=(0,0,1,-1,0),\ \ Z_4=(0,0,0,1,-1),$$
the Koszul vector is
$$Z_{J_\q}=(4,2,0,-2,-4)=4Z_1+6Z_2+6Z_3+4Z_4,$$
the metric cone is $C(J_\q)=\big\{\sum_{k=1}^4s_kZ_k:\ s_k>0\big\}$, and $Q(Z_{J_\q},Z_k)=20$ for $k=1,\dots,4$. We only need to look at the signs of the column sums of $J_\a$.

\begin{itemize}
    \item Take $J_\a$ defined in the basis $\{Z_1,Z_2,Z_3,Z_4\}$ as 
$$J_\a Z_1=Z_2,\quad J_\a Z_2=-Z_1,\quad J_\a Z_3=Z_4,\quad J_\a Z_4=-Z_3 .$$
The column sums are $(1,-1,1,-1)$, so $(M,J)$ admits a $G$-invariant CYT metric. Concretely, take
$$Z=Z_1+Z_2+Z_3+Z_4=(1,0,0,0,-1)\in C(J_\q).$$
Then $J_\a Z=Z_2-Z_1+Z_4-Z_3$ and
$$Q(Z_{J_\q},J_\a Z)=20(1-1+1-1)=0 ,$$
so condition (b) of Theorem~\ref{teo:main} holds.

\item Now consider $J_\a$ given by
$$J_\a Z_1=2Z_1-Z_2,\quad J_\a Z_2=5Z_1-2Z_2,\quad J_\a Z_3=2Z_3-Z_4,\quad J_\a Z_4=5Z_3-2Z_4 .$$
The column sums are $(1,3,1,3)$, all positive. Equivalently, for every $Z=\sum s_kZ_k\in C(J_\q)$
$$Q(Z_{J_\q},J_\a Z)=20s_1+60s_2+20s_3+60s_4>0 .$$
Hence no $Z\in C(J_\q)$ satisfies \eqref{eq:cond}, and by Theorem~\ref{teo:main} the complex manifold $(M,J)$ does not admit any $G$-invariant CYT metric.

\end{itemize}
\end{exa}

\section*{Acknowledgments}
The authors would like to thank Jorge Lauret for proposing the problem that gave rise to this work, during the course on Compact Homogeneous Complex Manifolds that he delivered at FAMAF (Universidad Nacional de Córdoba, Argentina, first semester 2026). We are also grateful to him for valuable discussions. The authors were supported by doctoral fellowships from CONICET (Consejo Nacional de Investigaciones Cient\'ificas y T\'ecnicas, Argentina).

\bibliographystyle{amsplain}
\bibliography{ref}

@misc{JL,
 author = {Jorge Lauret},
 title = {Compact homogeneous complex manifolds},
 year = {2026},
 howpublished = {Preprint, {arXiv}:2608.30747 [math.{DG}] (2026)},
 url = {https://arxiv.org/abs/2608.30747},
 arXiv = {arXiv:2608.30747}
}

@article{G,
title = {Geometry of compact complex homogeneous spaces with vanishing first Chern class},
journal = {Advances in Mathematics},
volume = {226},
number = {4},
pages = {3136-3159},
year = {2011},
issn = {0001-8708},
doi = {https://doi.org/10.1016/j.aim.2010.10.005},
url = {https://www.sciencedirect.com/science/article/pii/S0001870810003671},
author = {Gueo Grantcharov}
}

@article{FG1,
 author = {Fino, Anna and Grantcharov, Gueo},
 title = {{CYT} and {SKT} metrics on compact semi-simple {Lie} groups},
 fjournal = {SIGMA. Symmetry, Integrability and Geometry: Methods and Applications},
 journal = {SIGMA, Symmetry Integrability Geom. Methods Appl.},
 issn = {1815-0659},
 volume = {19},
 pages = {paper 028, 15},
 year = {2023},
 language = {English},
 doi = {10.3842/SIGMA.2023.028},
 zbMATH = {7707710},
 Zbl = {1518.53057}
}

@article{GGP,
 author = {Grantcharov, D. and Grantcharov, G. and Poon, Y. S.},
 title = {Calabi-{Yau} connections with torsion on toric bundles},
 fjournal = {Journal of Differential Geometry},
 journal = {J. Differ. Geom.},
 issn = {0022-040X},
 volume = {78},
 number = {1},
 pages = {13--32},
 year = {2008},
 language = {English},
 doi = {10.4310/jdg/1197320602},
 zbMATH = {5275500},
 Zbl = {1171.53044}
}

@article{W,
 author = {Wang, Hsien-Chung},
 title = {Closed manifolds with homogeneous complex structure},
 fjournal = {American Journal of Mathematics},
 journal = {Am. J. Math.},
 issn = {0002-9327},
 volume = {76},
 pages = {1--32},
 year = {1954},
 language = {English},
 doi = {10.2307/2372397},
 zbMATH = {3087482},
 Zbl = {0055.16603}
}

@article{S,
 author = {Samelson, H.},
 title = {A class of complex-analytic manifolds},
 fjournal = {Portugaliae Mathematica},
 journal = {Port. Math.},
 issn = {0032-5155},
 volume = {12},
 pages = {129--132},
 year = {1953},
 language = {English},
 url = {https://eudml.org/doc/114722},
 zbMATH = {3082611},
 Zbl = {0052.02405}
}

@article{P,
 author = {Podest{\`a}, Fabio},
 title = {Homogeneous {Hermitian} manifolds and special metrics},
 fjournal = {Transformation Groups},
 journal = {Transform. Groups},
 issn = {1083-4362},
 volume = {23},
 number = {4},
 pages = {1129--1147},
 year = {2018},
 language = {English},
 doi = {10.1007/s00031-017-9450-9},
 zbMATH = {6991410},
 Zbl = {1405.32020}
}

@article{NW,
 author = {Ni, Lei and Wallach, Nolan},
 title = {Compact, connected, complex manifolds that admit a compact transitive group of holomorphic automorphisms},
 fjournal = {Acta Mathematica Sinica. English Series},
 journal = {Acta Math. Sin., Engl. Ser.},
 issn = {1439-8516},
 volume = {42},
 number = {3},
 pages = {648--662},
 year = {2026},
 language = {English},
 doi = {10.1007/s10114-025-5100-7},
 zbMATH = {8197579},
 Zbl = {1591.32027}
}

@article{FG0,
 author = {Fino, Anna and Grantcharov, Gueo},
 title = {Properties of manifolds with skew-symmetric torsion and special holonomy},
 fjournal = {Advances in Mathematics},
 journal = {Adv. Math.},
 issn = {0001-8708},
 volume = {189},
 number = {2},
 pages = {439--450},
 year = {2004},
 language = {English},
 doi = {10.1016/j.aim.2003.10.009},
 url = {www.openaccessrepository.it/record/172306},
 zbMATH = {2136509},
 Zbl = {1114.53043}
}

@article{St,
title = {Superstrings with torsion},
journal = {Nuclear Physics B},
volume = {274},
number = {2},
pages = {253-284},
year = {1986},
issn = {0550-3213},
doi = {https://doi.org/10.1016/0550-3213(86)90286-5},
url = {https://www.sciencedirect.com/science/article/pii/0550321386902865},
author = {Andrew Strominger}
}

@article{H,
  title={Compactifications of the heterotic superstring},
  author={Christopher M. Hull},
  journal={Physics Letters B},
  year={1986},
  volume={178},
  pages={357-364},
  url={https://api.semanticscholar.org/CorpusID:122587502}
}

@article{GIP,
 author = {Gutowski, Jan and Ivanov, Stefan and Papadopoulos, George},
 title = {Deformations of generalized calibrations and compact non-{K{\"a}hler} manifolds with vanishing first {Chern} class},
 fjournal = {The Asian Journal of Mathematics},
 journal = {Asian J. Math.},
 issn = {1093-6106},
 volume = {7},
 number = {1},
 pages = {39--80},
 year = {2003},
 language = {English},
 doi = {10.4310/AJM.2003.v7.n1.a4},
 zbMATH = {2210052},
 Zbl = {1089.53034}
}

\end{document}